\documentclass[11pt,letterpaper]{article}
\usepackage[hmargin=1.1in,vmargin=0.85in]{geometry}
\usepackage{amsmath,amssymb,amsthm}
\usepackage{enumitem}
\usepackage[noend]{algpseudocode}
\usepackage{microtype}
\usepackage[hidelinks,pdfusetitle]{hyperref}

\newtheorem{theorem}{Theorem}[section]
\newtheorem{lemma}[theorem]{Lemma}
\newtheorem{proposition}[theorem]{Proposition}

\title{A shortcut to the \mbox{Hajnal--Szemer\'edi theorem}}
\author{Louis DeBiasio\thanks{Department of Mathematics, Miami University,
Oxford, OH, USA. E-mail: \texttt{debiasld@miamioh.edu}. Research supported
in part by AMS--Simons Research Enhancement Grants
for PUI Faculty GR001015.}}
\date{}

\begin{document}
\maketitle

\begin{abstract}
We give a short proof of the Hajnal--Szemer\'edi theorem on equitable colorings of graphs.  The proof begins by choosing a bipartition which maximizes a certain potential function across the cut. This method is based on earlier work of Lov\'asz and Catlin.  
\end{abstract}

\section{Introduction}

All graphs are finite and simple. An \emph{equitable $k$-coloring} is a proper $k$-coloring in which the sizes of any two color classes differ by at most one. Hajnal and Szemer\'edi~\cite{HS} proved the following conjecture of Erd\H{o}s~\cite{Erdos64}.

\begin{theorem}[Hajnal--Szemer\'edi]\label{thm:hs}
Let $k$ be a positive integer. If $G$ is a graph with $\Delta(G)\leq k-1$, then $G$ has an equitable $k$-coloring.
\end{theorem}

Hajnal and Szemer\'edi~\cite[p.~607]{HS} wrote of the details of their proof, ``They are rather technical, and the authors sincerely hope that simpler proofs will be found in the future.'' In 1973 Seymour~\cite[p.~202]{Seymour74} observed that his conjecture on powers of Hamiltonian cycles would have ``the remarkably difficult Hajnal--Szemer\'edi Theorem'' as a corollary. 

So it was a welcome development when almost 40 years later, Kierstead and Kostochka~\cite{KK} (see also \cite[Theorem~5.1]{KKY} and \cite[Sections~2.1--2.2]{KKX}) found a way to significantly simplify the analysis in the original proof while at the same time giving a polynomial time algorithm for obtaining such a coloring. While this certainly improved the situation, their resulting proof is still technically demanding. The purpose of this note is to give a different and arguably much simpler proof of the Hajnal--Szemer\'edi theorem. Our proof has its roots in a method of Catlin, who in turn credits earlier work of Lov\'asz. We discuss this connection in more detail in Section~\ref{sec:lovasz-catlin}.

\section{Bipartition lemmas and the main proof}

Suppose $|V(G)|=km$ with $k,m\ge2$. Our goal is to partition $V(G)$ into two nonempty sets $V_1,V_2$. Write $[2]=\{1,2\}$ and $|V_i|=mk_i+r_i$ with $0\le r_i\le m-1$. The $r_i$ vertices chosen from each $V_i$ must together form an independent set $S$ whose deletion also leaves the degree bounds needed for induction. Thus for all $i\in [2]$ we require
\[
   |S\cap V_i|=r_i\text{,~and~}
   \Delta(G[V_i\setminus S])\le k_i-1~\text{whenever } k_i\ge1.
\]
Each nonempty $G[V_i\setminus S]$ has $mk_i$ vertices with $k_i\le k-1$, so induction gives $k_i$ color classes of size $m$. Since $r_1+r_2$ is either $0$ or $m$, $S$ is empty or forms the final color class of size $m$.

If $G[V_i]$ has maximum degree $k_i\ge1$, let $T$ be a maximal independent set among its vertices of degree $k_i$. Deleting $T$ removes a neighbor of every other such vertex. Lemma~\ref{lem:cut} gives $|T|\le r_i$, and Lemma~\ref{lem:combine} lets us retain $T$ in $S$.

\begin{lemma}\label{lem:cut}
Let $k,m\ge2$ be integers and let $G$ be a graph on $km$ vertices with $\Delta(G)\leq k-1$. Choose a partition $\{V_1,V_2\}$ of $V(G)$ into nonempty parts maximizing the potential function
\[
   \Phi(V_1,V_2)=m\cdot e(V_1,V_2)-|V_1||V_2|,
\]
where $e(V_1,V_2)$ counts the edges across the cut.
Write $|V_i|=mk_i+r_i$ with $0\le r_i\le m-1$, and let $\Delta_i=\Delta(G[V_i])$. For all $i\in [2]$, we have the following:
\begin{enumerate}[label=\textup{(A\arabic*)},ref=A\arabic*,leftmargin=*,itemsep=0pt,parsep=3pt]
\item\label{eq:vertex} $\Delta_i\le k_i$.  Furthermore, if $|V_i|\ge2$ and $r_i\le\frac{m}{2}$, then $\Delta_i\le k_i-1$.
\item\label{eq:independent} Any independent set of vertices of degree $k_i$ in $G[V_i]$ has size at most $r_i$.
\end{enumerate}
\end{lemma}

\begin{proof}
Fix $i\in [2]$ and let $U\subsetneq V_i$ be a nonempty independent set whose vertices all have at least $d$ neighbors in $V_i$. These neighbors lie in $V_i\setminus U$, and each vertex of $U$ has at most $k-1-d$ neighbors in $V_{3-i}$. Moving $U$ to $V_{3-i}$ therefore gains at least $(2d-k+1)|U|$ crossing edges. Both parts remain nonempty since $U\subsetneq V_i$. By maximality of $\Phi$,
\begin{align*}
  0 &\leq \Phi(V_1,V_2)-\Phi(V_i\setminus U,V_{3-i}\cup U)\\
    &\leq (|V_i|-|U|)(|V_{3-i}|+|U|)-|V_1||V_2|-m|U|(2d-k+1)\\
    &=|U|\bigl(2(|V_i|-md)-m-|U|\bigr),
\end{align*}
where the last equality uses $|V_{3-i}|=km-|V_i|$. Dividing by $|U|$ and rearranging gives
\begin{equation}\label{eq:move}
   |U|\le 2\bigl(|V_i|-md\bigr)-m.
\end{equation}

If all vertices of $U$ have at least $k_i$ neighbors in $V_i$, then setting $d=k_i$ in \eqref{eq:move} gives
\begin{equation}\label{eq:move-ki}
   1\le |U|\le 2r_i-m\le r_i-1,
\end{equation}
since $U\ne\emptyset$ and $|V_i|-mk_i=r_i\le m-1$. If $|V_i|\ge2$ and $r_i\le\frac{m}{2}$, a vertex $v$ of degree at least $k_i$ in $G[V_i]$ would give $1\le 2r_i-m\le0$ on taking $U=\{v\}$. Thus $\Delta_i\le k_i-1$ in this case.

For \eqref{eq:vertex}, it remains to show that $\Delta_i\le k_i$. If $|V_i|\ge2$, take $U$ to consist of a vertex of degree $\Delta_i$ in $G[V_i]$. Rearranging \eqref{eq:move} gives $m\Delta_i\le |V_i|-\frac{m+1}{2}$. Since $|V_i|\le m(k_i+1)-1$, we have $\Delta_i\le k_i$. For a singleton part, $\Delta_i=k_i=0$.

The bound $|U|\le r_i-1$ in \eqref{eq:move-ki} proves \eqref{eq:independent} for nonempty proper $U$. The empty set has size at most $r_i$. If $V_i$ itself is an independent set of vertices of degree $k_i$ in $G[V_i]$, then $k_i=0$ and $|V_i|=r_i$.
\end{proof}

\begin{lemma}\label{lem:combine}
Let $k$ be a positive integer and let $H$ be a graph of maximum degree at most $k-1$ with vertex partition $\{V_1,V_2\}$. For all $i\in [2]$, let $I_i\subseteq V_i$ be independent. If
\[
   |V(H)|\ge k(|I_1|+|I_2|)-1,
\]
then there exists an independent set $S$ with $|S\cap V_i|=|I_i|$ for all $i\in [2]$. Moreover, $S$ can be chosen to contain all isolated vertices of $H[I_1\cup I_2]$.
\end{lemma}

\begin{proof}
Choose $S\subseteq V(H)$ maximizing the number of isolated vertices in $H[S]$ subject to two conditions: the set $S\cap V_i$ is independent of size $|I_i|$ for all $i\in [2]$, and all isolated vertices of $H[I_1\cup I_2]$ belong to $S$ and are isolated in $H[S]$. Note that $I_1\cup I_2$ satisfies both conditions.

Suppose $H[S]$ contains an edge $xy$. Its endpoints lie in different parts. Both $x$ and $y$ belong to $N_H[x]\cap N_H[y]$, and each closed neighborhood has size at most $k$, so
\[
   |N_H[S]|\le k|S|-2\le |V(H)|-1.
\]
Choose $w\notin N_H[S]$ and replace the endpoint of $xy$ in the same part as $w$ by $w$. Each $S\cap V_i$ is still independent of size $|I_i|$. All previously isolated vertices remain isolated, and $w$ is an additional isolated vertex. This contradicts the choice of $S$, so $S$ is independent.
\end{proof}

\begin{proof}[Proof of Theorem~\ref{thm:hs}]
We induct on $k$. If $k=1$, the graph has no edges, and if $k\ge |V(G)|$, we can give the vertices distinct colors. Otherwise, by adding a disjoint clique on at most $k-1$ vertices if necessary, we may assume that $|V(G)|=km$ with $m\ge2$. It suffices to find $k$ color classes of size $m$, since deleting the clique removes at most one vertex from each class.

Choose the partition in Lemma~\ref{lem:cut}. If $r_1+r_2=0$, then $|V_1|$ and $|V_2|$ are positive multiples of $m$, so \eqref{eq:vertex} gives $\Delta_i\le k_i-1$ for all $i\in [2]$. Take $S=\emptyset$ and color the two parts by induction with disjoint sets of colors to obtain $k_1+k_2=k$ classes of size $m$.

Otherwise $r_1+r_2=m$ and $k_1+k_2=k-1$. Label the parts so that $r_1\le r_2$. Since $r_1\le\frac{m}{2}$, \eqref{eq:vertex} gives $\Delta_1\le k_1-1$ whenever $k_1\ge1$. In $G[V_2]$, choose a maximal independent set $T$ among the vertices of degree $k_2$. By \eqref{eq:independent}, $|T|\le r_2$. Every vertex of degree $k_2$ in $G[V_2]$ belongs to $T$ or has a neighbor in $T$. Since $\Delta_2\le k_2$, it suffices to find an independent set $S\supseteq T$ with $|S\cap V_i|=r_i$.

A greedy choice in $V_i$ rules out at most $\Delta_i+1\le k_i+1$ vertices, including the chosen vertex. Since $|V_2|=mk_2+r_2\ge(k_2+1)r_2$, we can extend $T$ to an independent set $I_2$ of size $r_2$ in $V_2$. Each vertex of $T$ has $k_2$ neighbors in $V_2$ and hence at most $k-1-k_2=k_1$ in $V_1$, so
\[
   |V_1\setminus N(T)|\ge k_1(m-|T|)+r_1\ge(k_1+1)r_1,
\]
where $m-|T|\ge m-r_2=r_1$. Choose an independent set $I_1$ of size $r_1$ in $V_1\setminus N(T)$. All vertices of $T$ are isolated in $G[I_1\cup I_2]$. Since $|V(G)|=k(r_1+r_2)$, Lemma~\ref{lem:combine} gives an independent set $S\supseteq T$ with $|S\cap V_i|=r_i$.

By induction, each nonempty $G[V_i\setminus S]$ has $k_i$ color classes of size $m$. Use disjoint sets of colors on the two sides and give the remaining color to $S$, which has size $r_1+r_2=m$.
\end{proof}

\section{Relation to the work of Lov\'asz and Catlin}\label{sec:lovasz-catlin}

Lov\'asz~\cite[Theorem~1]{Lovasz66} obtained partitions with prescribed maximum-degree bounds by minimizing a function of the part sizes and internal edge counts. For $n=|V(G)|$ and $0<c\le1$, Catlin~\cite[p.~166, Theorem~2.1]{Catlin78} considered
\[
   F_c(V_1,V_2)
   =e(V_1,V_2)+\frac{c}{2}\bigl(|V_1|^2+|V_2|^2\bigr)
   =e(V_1,V_2)-c|V_1||V_2|+\frac{cn^2}{2}.
\]
For $c=\frac{\Delta(G)}{n-1}$, a maximizing cut with part sizes as close as possible satisfies $\Delta_i\le c(|V_i|-1)$ for all $i\in [2]$. Catlin applied related cuts to extremal problems on packing triangles~\cite{Catlin79} and copies of $K_4$~\cite[p.~166]{Catlin80}. He gave graphs of even order in which these bounds force unequal parts.

Kostochka~\cite{Kostochka82} adapted Catlin's coloring algorithm~\cite{Catlin78color} to triangle-free graphs, and Rabern~\cite{Rabern11} further developed this method to restrict which components can occur in parts with prescribed maximum-degree bounds. For example, in a part with bound $d$, he can require all $d$-regular components to be cliques.

If $|V_i|=mk_i$, the degree bound $\Delta_i\le k_i-1$ needed for induction is equivalent to $\Delta_i\le\frac{|V_i|-1}{m}$. This suggests taking $c=\frac{1}{m}$ in Catlin's function. Since $mF_{1/m}=\Phi+\frac{n^2}{2}$, $F_{1/m}$ and $\Phi$ have exactly the same maximizers among partitions into two nonempty parts. Catlin's own degree bound already suffices if both part sizes are multiples of $m$, since $\frac{\Delta(G)}{km-1}<\frac{1}{m}$ under the hypotheses of Lemma~\ref{lem:cut}.

When $r_1+r_2=m$, we reserve one color class for both remainders. To lower the maximum degree where needed, we want the $r_i$ vertices from $V_i$ in this class to include a maximal independent set among the vertices of degree $k_i$ in $G[V_i]$. Lemma~\ref{lem:cut} gives $|U|\le r_i$ for any independent set $U$ of these vertices. The remainder appears in the estimate for the change in $\Phi$ because $|V_i|-md$ in \eqref{eq:move} equals $r_i$ when $d=k_i$. Lemma~\ref{lem:combine} lets us retain a maximal such set in the shared class, so every remaining vertex of degree $k_i$ in $G[V_i]$ loses a neighbor.

\filbreak
\section*{AI declaration}

The main idea of this proof was given by ChatGPT 6.2 Astra in response to the author's prompt to find an alternate, simpler proof of the Hajnal-Szemer\'edi theorem. (Thank you to the ChatGPT for Academic Researchers program for providing access to this model.)  I significantly reorganized and rewrote the proof to make it more understandable.  I also expanded the introduction and comparison sections to help put everything into proper context.

\section*{Acknowledgements}

Thank you to Hal Kierstead, Sasha Kostochka, and Theo Molla for their helpful comments.

\filbreak
\appendix
\section{The cut algorithm and its running time}

Kierstead and Kostochka~\cite[Theorem~3.2]{KK} gave an $O(n^5)$-time algorithm for finding the equitable coloring in Theorem~\ref{thm:hs}, where $n=|V(G)|$. Mydlarz and Szemer\'edi independently found a polynomial-time algorithm. The four authors~\cite[p.~218 and Theorem~4]{KKMS} later obtained the bound $O(kn^2)$.  We show that the proof given above can also be adapted to give a polynomial of the same running time. 

\begin{proposition}\label{prop:cut-algorithm}
Given a positive integer $k$ and an $n$-vertex graph of maximum degree at most $k-1$, the cut algorithm finds an equitable $k$-coloring in $O(kn^2)$ time.
\end{proposition}

\begin{proof}
If $k=1$, use a single color. If $k\ge n$, give the vertices distinct colors. Otherwise, let $m=\lceil\frac{n}{k}\rceil$ and add a disjoint clique on $km-n$ vertices if necessary. The resulting graph $G$ has $N=km\le 2n-1$ vertices. With $m$ fixed, the procedure $\textsc{Color}(H,q)$ takes a graph $H$ on $p=mq$ vertices with $\Delta(H)\le q-1$ and returns $q$ color classes of size $m$. Apply it to $(G,k)$ and delete the added vertices from their classes. The clique meets each class at most once, so the resulting coloring is equitable.

The procedure moves a vertex across the cut if a degree bound in \eqref{eq:vertex} fails. If an extra color class $S$ is needed, it also tests whether the greedy set $T$ fits in $S\cap V_2$.

\begin{algorithmic}
\Function{Color}{$H,q$}
  \State \textbf{if} $q=1$ \textbf{then} \Return $\{V(H)\}$
  \State Start with a singleton part and its complement.
  \Loop
    \State Write $|V_i|=mk_i+r_i$ with $0\le r_i\le m-1$ for all $i\in [2]$.
    \State Label the parts so that $r_1\le r_2$ and let $\Delta_i=\Delta(H[V_i])$.
    \If{there exists $i\in [2]$ with $|V_i|\ge2$ and $2(|V_i|-m\Delta_i)\le m$}
      \State Move a vertex of degree $\Delta_i$ in $H[V_i]$ to $V_{3-i}$ and \textbf{continue}.
    \EndIf
    \State \textbf{if} $r_1+r_2=0$ \textbf{then break}
    \State Greedily choose a maximal independent set $T$ among the vertices of degree $k_2$ in $H[V_2]$.
    \State \textbf{if} $|T|\le r_2$ \textbf{then break}
    \State Move $T$ from $V_2$ to $V_1$.
  \EndLoop
  \State $S\gets\emptyset$
  \If{$r_1+r_2=m$}
    \State Greedily extend $T$ to an independent set $I_2$ of size $r_2$ in $H[V_2]$.
    \State Greedily choose an independent set $I_1$ of size $r_1$ in $V_1\setminus N_H(T)$.
    \State $S\gets I_1\cup I_2$
    \While{$H[S]$ contains an edge $xy$}
      \State Choose $w\in V(H)\setminus N_H[S]$.
      \State Replace the endpoint of $xy$ in the same part as $w$ by $w$.
    \EndWhile
  \EndIf
  \State For all $i\in [2]$ with $k_i\ge1$, call \Call{Color}{$H[V_i\setminus S],k_i$}.
  \State \Return the classes from these calls, together with $S$ if $S\ne\emptyset$.
\EndFunction
\end{algorithmic}

Every set $U$ moved across the cut violates \eqref{eq:move}. For a singleton of internal degree $\Delta_i$, the violation is exactly $2(|V_i|-m\Delta_i)\le m$. When $U=T$ is moved, $|T|\ge r_2+1$, whereas \eqref{eq:move-ki} with $i=2$ would require $|T|\le r_2-1$. Also $T\ne V_2$, since $T=V_2$ would give $k_2=0$ and $|T|=r_2$. The calculation proving \eqref{eq:move} shows that moving $U$ increases $\Phi$ by at least $|U|$, so the cut loop terminates.

At the final cut, the singleton test gives \eqref{eq:vertex}. If $r_1+r_2=m$, then $|T|\le r_2$, so the greedy choices of $I_1,I_2$ are possible by the proof of Theorem~\ref{thm:hs}. All vertices of $T$ are isolated in $H[I_1\cup I_2]$ and remain in $S$ through the exchanges of Lemma~\ref{lem:combine}. Thus in both cases each nonempty $H[V_i\setminus S]$ has $mk_i$ vertices and maximum degree at most $k_i-1$. Since $k_i\le q-1$ and $q=k_1+k_2+\frac{|S|}{m}$, induction on $q$ gives $q$ classes of size $m$.

\filbreak
\noindent\emph{Running time.}
The initial singleton cut minimizes $|V_1||V_2|$, so the total increase in $\Phi$ in one call is at most $m$ times the number of edges crossing its final cut. The endpoints of such an edge never occur together in a descendant call. Calls in different branches have disjoint vertex sets, so each edge of $G$ is counted at most once. Hence
\[
   \sum_{\text{moves }U}|U|\le m|E(G)|=O(mNk)=O(N^2).
\]

Use adjacency lists for $H$. Store the size of each part and group its vertices by internal degree in doubly linked lists, with a pointer from each vertex to its entry. Interchanging the names of the parts takes constant time. Scanning the $q$ list heads finds a vertex of maximum internal degree in $O(q)$ time. To form $T$, scan the list of vertices of degree $k_2$ in $H[V_2]$, choosing each unmarked vertex and marking its closed neighborhood in $H$. The chosen neighborhoods cover the list and have total size at most $q|T|$, so choosing $T$ and clearing its marks takes $O(1+q|T|)$ time. To move a vertex of $U$, scan its adjacency list and update its entry and those of its neighbors. Finding and moving $U$ thus costs $O(q|U|)$ time. Since $q\le k$, the cut moves take $O(k\sum |U|)=O(kN^2)$ time in total.

In each call, initializing the lists, testing the final cut, making the greedy choices for $S$, and forming the recursive subgraphs take $O(pq)$ time altogether. For an exchange in $S$, a scan of the adjacency lists finds an edge of $H[S]$ and a vertex outside $N_H[S]$ in $O(pq)$ time. Each exchange decreases the number of nonisolated vertices in $H[S]$, so there are at most $|S|\le m$ exchanges. These steps therefore take $O(mpq)=O(p^2)$ time per call. At any fixed depth the subgraphs are vertex-disjoint, so $\sum p^2\le N^2$. There are at most $k$ levels since the number of colors decreases along each branch. Including the cut moves gives a total of $O(kN^2)=O(kn^2)$ time.
\end{proof}

\end{document}